\documentclass[11pt]{article}
\usepackage[margin=2.4cm]{geometry}
\usepackage{amsmath,amssymb,amsthm}
\usepackage{xcolor}
\usepackage{tikz}
\usetikzlibrary{patterns,arrows.meta,calc}
\usepackage{pgfplots}
\pgfplotsset{compat=1.16}
\usepackage{graphicx}
\usepackage{hyperref}

\newtheorem{theorem}{Theorem}
\newtheorem{lemma}[theorem]{Lemma}
\newtheorem{proposition}[theorem]{Proposition}
\theoremstyle{remark}
\newtheorem{remark}[theorem]{Remark}
\newcommand{\todo}[1]{\textcolor{red!70!black}{\textbf{[#1]}}}

\title{The effect of geometry on predator--prey systems with 
	restricted predation domains}
\author{Henri Berestycki$^{1,2,3}$ \qquad C. Alex Safsten$^{1}$\\[1ex]
\small $^1$ Department of Mathematics, University of Maryland, College Park, MD 20742, USA\\
\small $^2$ \'Ecole des Hautes \'Etudes en Sciences Sociales, Paris, France\\
\small $^3$ Institute for Advanced Study, Hong Kong University of Science and Technology, Hong Kong}
\date{\today}

\begin{document}
\maketitle
\begin{abstract}
We investigate the effect of spatial geometry on coexistence in a reaction--diffusion predator--prey system with a bistable prey growth function in a setting where the predators are confined to a domain which is a subset of the prey domain. Due to the bistable nature of the prey growth function, the existence of coexistence equilibria depends on the geometry of the prey domain, the predator domain, and the exclusion zone---the portion of the prey domain inaccessible to the predators. Our main result is that convex prey domains whose exclusion zones contain a sufficiently large ball support equilibria in which both species coexist, regardless of the placement of the predator domain. We prove this result by first identifying, via topological degree theory, a general sufficient condition for such coexistence equilibria which can be applied in many geometric settings. Then we demonstrate through a sliding argument that the convex prey domain with a large exclusion zone meets this condition. By contrast, we show that, in an appropriate parameter regime, a non-convex dumbbell-shaped prey domain where predators occupy one of two disks connected by a sufficiently narrow channel cannot support a coexistence equilibrium.  Numerical continuation illustrates how a computed branch of coexistence equilibria disappears as the domain varies.
\end{abstract}



\section{Introduction}
\label{sec:introduction}

The survival of a population depends on its continued access to vital resources, which in turn depends on the geometric relationship between the spatial distribution of those resources and the population itself. In the case of predator and prey populations, this relationship involves the geometries of their respective habitats. We study such a predator--prey interaction through a system of reaction--diffusion equations, with the predator habitat contained in the prey habitat. The region described as the predator habitat may represent either the territory to which predators confine themselves or, more generally, the region in which predation occurs. An example of the former arises from the territorial behavior of wolves, which creates buffer zones of reduced predation between neighboring packs~\cite{LewisMurray1993,Mech1977}. An example of the latter arises in fisheries through the establishment of marine protected areas (MPAs), particularly no-take marine reserves, in which fishing is prohibited~\cite{GellRoberts2003,LesterEtAl2009}. We show that geometry in these settings plays a critical role in determining whether the interaction between predator and prey can be sustained. In particular, the \emph{exclusion zone}---the portion of the prey habitat protected from predation---may serve as a refuge, protecting the prey while providing the predators with a reserve of prey. However, as we shall see, the existence of coexistence equilibria depends on the size and shape of the exclusion zone, the geometry of the prey habitat, and the interface between the exclusion zone and the predator habitat.

\subsection{Mathematical model}

To formulate the model, we consider a predator--prey system with a prey density $u$ defined on a bounded connected domain $\Omega\subset\mathbb R^N$ and a predator density $v$ defined on a subset $A\subset \Omega$. Both species diffuse in their respective domains, with diffusion rates $d_u,d_v>0$ respectively, and are subject to reflecting boundary conditions at the edges of their respective domains. The prey grow according to a bistable growth function $f(u)$ incorporating a \emph{strong Allee effect}. This means that the per capita growth rate of prey is negative beneath a critical, self-sustaining density $\theta>0$ (the \emph{Allee threshold}), and positive between $\theta$ and the carrying capacity $1$. Specifically, we assume that $f$ satisfies the following:
\begin{enumerate}
\item[(F1)]  $f$ is locally Lipschitz on $[0,\infty)$.
\item[(F2)] There are exactly three roots of $f$: $0$, $1$, and $\theta\in (0,1)$.
\item[(F3)] For $x\in (\theta,1)$, $f(x)>0$ and for $x\in(0,\theta)$, $f(x)<0$.
\item[(F4)] $f(x)<0$ for $x>1$.
\item[(F5)] $\int_0^1 f(x)\,dx>0$.
\end{enumerate}
Being subject to the Allee effect implies that if predators drive prey beneath the Allee threshold globally, their population cannot recover, leading to the extinction of both species. Assumption (F5) ensures that the positive stable equilibrium of the prey equation is energetically favored over the extinction state. In particular, there exists a unique $c_0\in(\theta,1)$ such that
\begin{equation}\label{eq:c_0}
\int_0^{c_0}f(s)\,ds=0.
\end{equation}
A typical example of a growth function satisfying these assumptions is
\begin{equation}
f(u)=u(1-u)(u-\theta),
\qquad 0<\theta<\frac12.
\end{equation}

The prey are killed by the predators according to a Lotka-Volterra interaction $\beta\mathbf 1_A uv$ where $\beta>0$ is the predation rate and $\mathbf 1_A$ is an indicator function ensuring that predation occurs only in $A$. The predator population in turn grows in $A$ at a rate $\alpha uv$ where $\alpha>0$ is the conversion rate, and dies at the linear rate $\gamma v$, with $\gamma>0$. Thus, the full model is
\begin{equation}\label{eq:full_model}
\begin{cases}
	u_t-d_u\Delta u=f(u)-\beta\mathbf 1_A uv & x\in\Omega\\
	v_t-d_v\Delta v=\alpha u v-\gamma v & x\in A\\
	\partial_\nu u=0 & x\in\partial\Omega\\
	\partial_\nu v=0 & x\in\partial A.
\end{cases}
\end{equation}
Throughout this paper, we assume that $\gamma<\alpha$ so the predator population experiences positive growth when prey are at their carrying capacity.

Our principal interest is in the existence of stationary solutions of \eqref{eq:full_model} in which both species are present. We call a pair $(u,v)$ a \emph{coexistence equilibrium} if it is a bounded weak solution of
\begin{equation}\label{eq:equilibria}
\begin{cases}
	-d_u\Delta u=f(u)-\beta\mathbf 1_Auv
	& x\in\Omega,\\
	-d_v\Delta v=\alpha uv-\gamma v
	& x\in A,\\
	\partial_\nu u=0
	& x\in\partial\Omega,\\
	\partial_\nu v=0
	& x\in\partial A,
\end{cases}
\end{equation}
with $u\in H^1(\Omega)$, $v\in H^1(A)$, $u>0$ in $\Omega$, and $v>0$ in $A$. We refer to equilibria of the form $(U,0)$ as \emph{predator-free equilibria}. In what follows, we investigate how the geometry of $\Omega$ and $A$ determines the existence of coexistence equilibria.

\subsection{Geometry and coexistence}
\label{sec:main_results}

In our previous work \cite{OP}, we investigated the role of exclusion zones in facilitating coexistence solutions to our model \eqref{eq:equilibria}. In particular, we showed that a coexistence equilibrium exists when the predator domain $A$ is surrounded by a sufficiently large annulus contained in the exclusion zone. While this result establishes that the exclusion of predators from a sufficiently large portion of the prey domain can lead to coexistence of both species, the geometric requirements imposed on the exclusion zone are somewhat specific. Here, we examine in more generality the role of the geometries of the predator and prey domains in determining the existence of coexistence equilibria. In particular, we seek to understand when a sufficiently large exclusion zone guarantees a coexistence equilibrium and how the geometry of the prey and predator habitats can prevent coexistence.

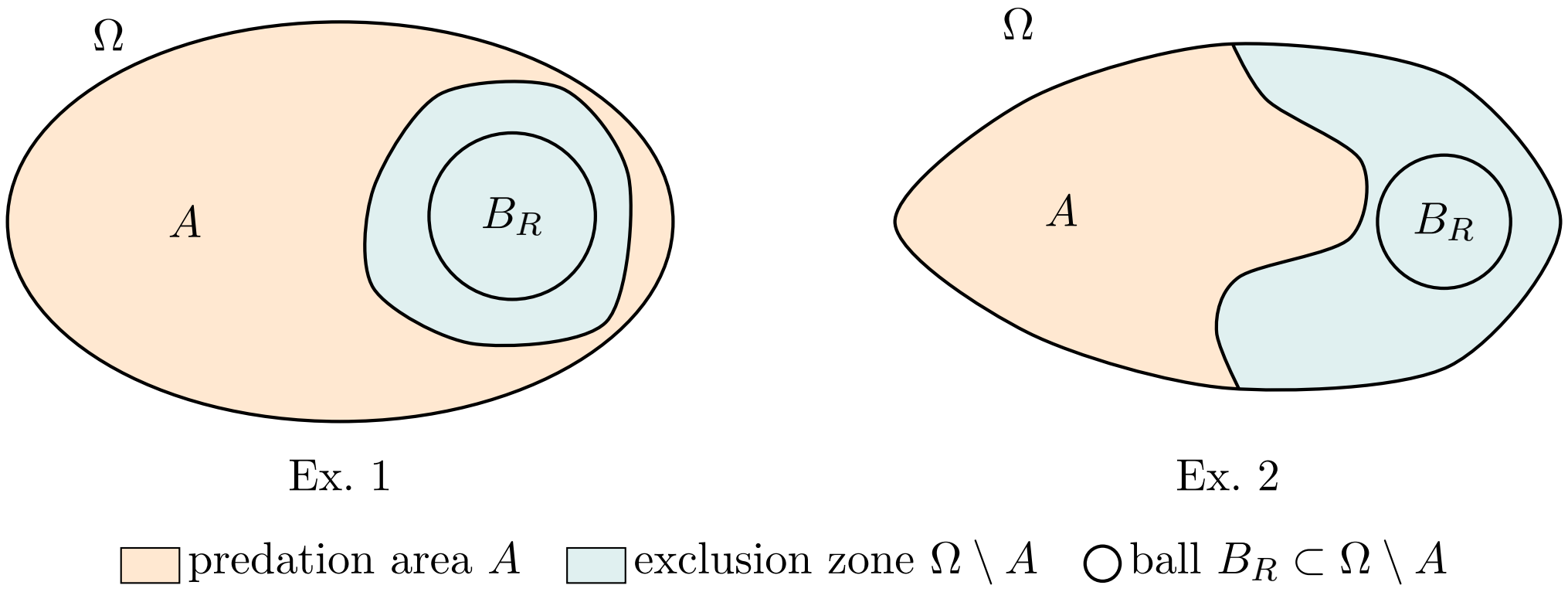
\begin{figure}[ht]
\centering
\begin{tikzpicture}[scale=0.95]
	\begin{scope}
		\fill[orange!18] (0,0) ellipse (3 and 1.8);           
		\fill[teal!12,smooth cycle]
		plot coordinates {(0.3,0.3) (0.9,1.15) (2.0,1.2) (2.6,0.4) (2.4,-0.9) (1.2,-1.1) (0.3,-0.6)};
		\draw[thick,smooth cycle]
		plot coordinates {(0.3,0.3) (0.9,1.15) (2.0,1.2) (2.6,0.4) (2.4,-0.9) (1.2,-1.1) (0.3,-0.6)};
		\draw[thick] (1.55,0.05) circle (0.75);
		\node at (1.55,0.05) {$B_R$};
		\draw[thick] (0,0) ellipse (3 and 1.8);
		\node at (-1.4,0) {$A$};
		\node[below] at (0,-2.0) {Ex.~1};
		\node[above left] at (-1.8,1.4) {$\Omega$};
	\end{scope}
	\begin{scope}[xshift=8cm]
		\def\eggpts{(-3,0) (-1.8,1.1) (0,1.6) (2,1.3) (3,0) (2,-1.3) (0,-1.5) (-1.8,-1.0)}
		\begin{scope}
			\clip plot[smooth cycle] coordinates {\eggpts};
			\fill[teal!12] (-4,-2) rectangle (4,2);
			\fill[orange!18] plot[smooth] coordinates {(0,1.7) (0.35,1.1) (1.2,0.55) (1.1,-0.15) (0.1,-0.5) (-0.1,-1.0) (0.2,-1.7)}
			-- (-4,-2) -- (-4,2) -- cycle;
			\draw[thick] plot[smooth] coordinates {(0,1.7) (0.35,1.1) (1.2,0.55) (1.1,-0.15) (0.1,-0.5) (-0.1,-1.0) (0.2,-1.7)};
		\end{scope}
		\draw[thick] plot[smooth cycle] coordinates {\eggpts};
		\draw[thick] (1.95,0) circle (0.6);
		\node at (1.95,0) {$B_R$};
		\node at (-1.5,0.1) {$A$};
		\node[below] at (0,-2.0) {Ex.~2};
		\node[above left] at (-1.6,1.5) {$\Omega$};
	\end{scope}
\end{tikzpicture}

\smallskip
\begin{tabular}{@{}l@{\,}l@{\hspace{1em}}l@{\,}l@{\hspace{1em}}l@{\,}l@{}}
	\tikz[baseline=0.5ex]\draw[fill=orange!18] (0,0) rectangle (0.5,0.3); & predation area $A$ &
	\tikz[baseline=0.5ex]\draw[fill=teal!12] (0,0) rectangle (0.5,0.3); & exclusion zone $\Omega\setminus A$ &
	\tikz[baseline=-0.5ex]\draw[thick] (0,0) circle (0.15); & ball $B_R\subset\Omega\setminus A$
\end{tabular}
\caption{Two examples of prey domain $\Omega$ and predator domain $A$. The exclusion zone $\Omega\setminus A$ contains a ball $B_R$.}
\label{fig:examples}
\end{figure}

The primary result of this paper is that convex prey domains $\Omega$ support coexistence solutions provided the exclusion zone contains a large enough ball:
\begin{theorem}\label{thm:convex_coexistence}
Suppose $\Omega\subset\mathbb R^N$ is a convex, bounded, $C^2$ domain and $A\subset\Omega$ is a connected $C^2$ domain. For each $\eta\in(0,1)$, there exists $R_0=R_0(\eta,d_u,f,N)>0$ such that if, for some $R\geq R_0$ and $a\in\Omega\setminus A$,
\begin{equation}
	B_R(a)\subset\Omega\setminus A,
\end{equation}
then \eqref{eq:full_model} admits a coexistence equilibrium $(u,v)$ satisfying $0<u<1$ and $v>0$. Moreover,
\begin{equation}
	u(x)\geq1-\eta\qquad\text{in }B_{R/2}(a).
\end{equation}
\end{theorem}
This is in stark contrast to the coexistence result in \cite{OP}, which requires a much stricter relationship between the predator and prey domains. Indeed, Theorem \ref{thm:convex_coexistence} places no requirements at all on the predator domain geometry aside from its connectedness, regularity, and that it leave a large enough exclusion zone. Figure \ref{fig:examples} provides some examples of how the predator domain may be situated in the prey domain.

The first step toward a proof of Theorem \ref{thm:convex_coexistence} involves a general coexistence result in which the geometric conditions (such as those employed in \cite{OP}) are replaced by two analytic conditions. The first is the existence of a nontrivial subsolution to the prey equation supported in the exclusion zone. Such a subsolution provides a lower bound on the prey density in the coexistence equilibrium constructed by the theorem, independently of the predator density. The second concerns the ability of predators to invade predator-free equilibria lying above this subsolution. To characterize this property, given $w\in C(\overline\Omega)$, we denote by $\lambda[w]$ the principal Neumann eigenvalue of the operator $-d_v\Delta+\gamma-\alpha w$ on $A$. If $(U,0)$ is a predator-free equilibrium, then $\lambda[U]<0$ indicates that it is susceptible to invasion by predators. We establish the following result:
\begin{theorem}\label{thm:general_coexistence}
Let $\Omega\subset\mathbb R^N$ and $A\subset\Omega$ be bounded, connected $C^2$ domains. Suppose there exists $\zeta\in H^1(\Omega)\cap C(\overline\Omega)$, $\zeta\not\equiv0$, satisfying $0\leq\zeta<1$ on $\overline\Omega$, $\zeta=0$ in $A$, and
\begin{equation}
	d_u\int_\Omega\nabla\zeta\cdot\nabla\varphi\,dx
	\leq\int_\Omega f(\zeta)\varphi\,dx
\end{equation}
for all nonnegative $\varphi\in H^1(\Omega)$. Assume also that every solution $U$ of
\begin{equation}\label{eq:prey_only}
	\begin{cases}
		-d_u\Delta U=f(U) & x\in\Omega,\\
		\partial_\nu U=0 & x\in\partial\Omega
	\end{cases}
\end{equation}
satisfying $\zeta\leq U\leq1$ also satisfies
\begin{equation}\label{eq:predator_invasibility}
	\lambda[U]<0.
\end{equation}
Then there exists a coexistence equilibrium $(u,v)$ of \eqref{eq:full_model} with $\zeta<u<1$ on $\overline\Omega$ and $v>0$ on $\overline A$.
\end{theorem}
The proof of Theorem \ref{thm:general_coexistence} employs a topological degree argument adapted from that developed in \cite{OP}. The utility of the theorem is that it separates the geometry of the predator and prey domains from the analytic properties required for the topological degree argument. With this theorem in place, the remainder of the proof of coexistence in convex prey domains reduces to showing that the analytic conditions of Theorem \ref{thm:general_coexistence} are satisfied. 

The role of convexity in Theorem \ref{thm:convex_coexistence} is perhaps not immediately apparent, since the subsolution $\zeta$ required by Theorem \ref{thm:general_coexistence} is constructed in the ball $B_R(a)$. Convexity is used to verify the spectral condition \eqref{eq:predator_invasibility} by showing that the only prey-only equilibrium satisfying $\zeta\leq U\leq1$ is $U\equiv1$. Indeed, by choosing $R$ large enough, we can ensure $\max\zeta>c_0$ as defined in \eqref{eq:c_0}. A sliding argument relying on the convexity of $\Omega$ then establishes $U\geq\max\zeta>c_0$. Integrating the prey equation shows that $U\equiv1$, and hence $\lambda[U]<0$ (see Lemma~\ref{lem:eigenvalue_properties} below).

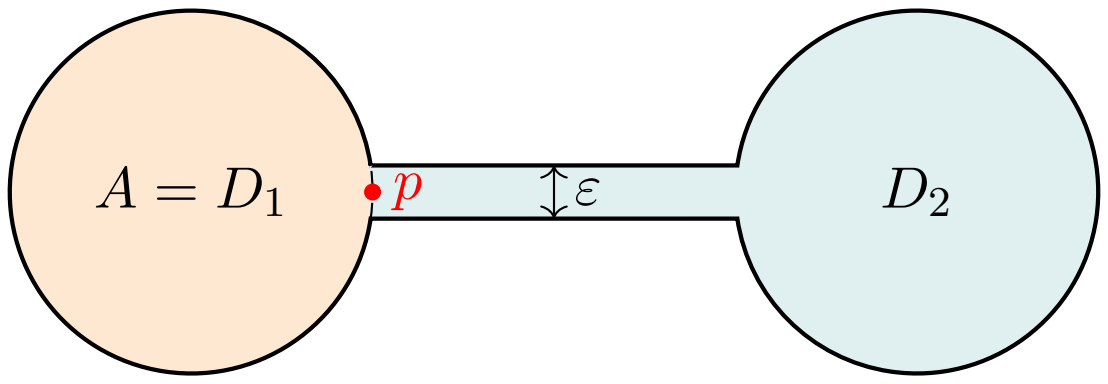
\begin{figure}[ht]
\centering
\begin{tikzpicture}[scale=.8]
	\draw[fill=orange!18] (-3,0) circle (1.5);
	\draw[fill=teal!12] (3,0) circle (1.5);
	\fill[teal!12] (-1.52,-.22) rectangle (1.52,.22);
	\draw[thick] (-1.516,.22)--(1.516,.22) arc[start angle=171.57,end angle=-171.57,radius=1.5] --(-1.516,-.22) arc[start angle=-8.43,end angle=-351.57,radius=1.5]--cycle;
	\draw[dashed] (-1.516,-.22) arc[start angle=-8.43,end angle=8.43,radius=1.5];
	\node at (-3,0) {$A=D_1$}; \node at (3,0) {$D_2$};
	\fill[red] (-1.5,0) circle (2pt) node[right] {$p$};
	\draw[<->] (0,-.22)--(0,.22) node[midway,right] {$\varepsilon$};
\end{tikzpicture}
\caption{The dumbbell domain $\Omega_\varepsilon$ consisting of two fixed disks, one of which is the predator domain $A$, and a thin channel of width $\varepsilon$. The channel meets the predator domain in a neighborhood of the point $p$.}
\label{fig:dumbbell_main}
\end{figure}

The relatively subtle role played by convexity in the proof of Theorem \ref{thm:convex_coexistence} leads one to wonder whether convexity is really needed. Does coexistence follow solely from the condition that the exclusion zone contains a sufficiently large ball? Our next result shows that the result of Theorem \ref{thm:convex_coexistence} may not hold in non-convex domains. Consider a dumbbell-shaped prey domain $\Omega_\varepsilon$  consisting of two disks $D_1$, $D_2$ of radius $R$ whose centers are separated by a distance $L>2R$ and joined by a channel of width $\varepsilon$ (see Figure \ref{fig:dumbbell_main}). The predator domain is $A=D_1\subset\Omega_\varepsilon$. More precisely, for $0<\varepsilon<2R$, let $D_1$ and $D_2$ be centered at $(-L/2,0)$ and $(L/2,0)$, respectively, and let $C_\varepsilon=(-L/2,L/2)\times(-\varepsilon/2,\varepsilon/2)$. The prey domain is
\begin{equation}\label{eq:dumbbell_geometry}
\Omega_\varepsilon=D_1\cup C_\varepsilon\cup D_2.
\end{equation}
For the analytical result below, we restrict to $0<\varepsilon\leq R$.
Then we show the following.
\begin{theorem}\label{thm:dumbbell}
Suppose that the model parameters and prey growth function $f$ satisfy
\begin{equation}\label{eq:eigenvalue_condition}
	\sup_{0<s\leq1}
	\left(
	\frac{f(s)}{s}
	-\frac{d_u}{d_v}(\alpha s-\gamma)
	\right)<0.
\end{equation}
Then there exists $\varepsilon_0>0$ with $\varepsilon_0\leq R$ such that, for $0<\varepsilon<\varepsilon_0$, the system \eqref{eq:full_model} posed on $\Omega=\Omega_\varepsilon$ and $A=D_1$ admits no coexistence equilibrium.
\end{theorem}

It is important to note that the radius $R$ of the dumbbell disks in $\Omega_\varepsilon$ may be taken arbitrarily large. Thus, even a very large exclusion zone may not lead to coexistence if the interface between the predator habitat and the exclusion zone is not sufficiently large that the diffusion of prey into the predator zone can support a predator population. To establish the theorem, we study the limiting behavior of hypothetical coexistence equilibria as the channel width tends to zero. The principal difficulty lies in recovering the homogeneous Neumann boundary condition for the limiting prey density on the predator disk as the aperture connecting it to the channel vanishes. We then use an integral identity relating the limiting prey and predator equations to obtain a contradiction under condition \eqref{eq:eigenvalue_condition}.

Finally, we complement our analytical results with a numerical investigation of the equilibria in the dumbbell geometry. Using numerical continuation, we study how the existence and stability of equilibria depend on the width of the channel connecting the two disks. As the channel narrows, a branch of coexistence equilibria is found to first lose stability through a Hopf bifurcation and subsequently meet a branch of nonconstant predator-free equilibria in a transcritical bifurcation. The continuation of the predator-free branch further reveals the existence of spectrally stable, non-invasible predator-free equilibria, illustrating the effect of geometry on the ability of predators to invade the prey habitat.

Taken together, the results of this paper show how the geometries of the predator habitat, prey habitat, and exclusion zone work together to either permit or prevent coexistence equilibrium solutions to \eqref{eq:equilibria}.

\subsection{Related work}
\label{sec:related_work}

The present work lies at the intersection of two areas of research in reaction--diffusion equations. The first concerns the effects of spatial restrictions on interactions between species, particularly the role of protection zones in predator--prey systems. The second concerns the influence of domain geometry on the existence and spatial structure of solutions to nonlinear partial differential equations. We discuss related work in both areas and its connection to the results presented here.

The interaction between protection, dispersal, and Allee effects has been investigated in the context of the design of marine reserve networks; see, for example, \cite{WhiteBaskettHastings2021}. In a related fisheries setting, Bressan, Coclite, and Shen~\cite{BressanCocliteShen2013} study the optimal harvesting of a diffusing population and discuss the establishment of marine parks where harvesting is excluded. Their model contains a population loss term proportional to both the population density and the harvesting effort. In our model, the corresponding loss is generated by a predator population whose density is itself governed by a reaction--diffusion equation.

Du and Shi~\cite{DuShi2006} studied a diffusive predator--prey system in which predators are excluded from a protection zone within the prey domain. For their model, with logistic prey growth, a Holling type II functional response, and predators that can persist in the absence of prey, a threshold for the size of the protection zone is characterized in terms of a principal Dirichlet eigenvalue. Du, Peng, and Wang~\cite{DuPengWang2009} subsequently examined the effect of a protection zone in a diffusive Leslie predator--prey model, illustrating the dependence of the effects of protection on the predator dynamics. An important distinction between models with logistic and bistable prey growth is that, in the former, the ability of a protected region to sustain a prey population can be characterized in terms of a linear eigenvalue problem, whereas in the latter the existence of positive solutions to a nonlinear elliptic problem plays a central role.

Of particular relevance to the present work is the study of Cui, Shi, and Wu~\cite{CuiShiWu2014}, who considered a predator--prey model with a strong Allee effect, a Holling type II functional response, and a protection zone. As in our work, they construct a prey subsolution from a positive Dirichlet solution in the protected region. They establish conditions on the protection zone and the initial prey population under which overexploitation by the predators does not lead to prey extinction, and they also study coexistence equilibria by means of bifurcation theory. In particular, they identify the question of whether predators can persist when the protection zone is sufficiently large to prevent prey extinction as a direction for further investigation. Our previous work \cite{OP} and the present paper address the corresponding question of the existence of coexistence equilibria, with particular emphasis on the geometry of the predator and prey habitats. Other studies of protection zones in systems with strong Allee effects include the work of Min and Wang~\cite{MinWang2018}, who considered overexploitation and bifurcation of nonconstant equilibria in a ratio-dependent model, and that of Zhang, Lou, and Wang~\cite{ZhangLouWang2022}, who investigated the existence and nonexistence of nonconstant positive equilibria as well as the dynamics of another predator--prey model with protection.

Further developments in the study of protection zones include critical refuge-size results for other growth and predation laws~\cite{XuZou2024} and the incorporation of advection into models of protection zones in open habitats~\cite{MaTang2023,QiuNieLiu2026}. In related single-species models, protection zones may instead be represented by spatial variation in the population growth law. For example, Henderson and Li~\cite{HendersonLi2026} investigate the dependence of positive steady states on the size of a protected region in a reaction--advection--diffusion equation with a strong Allee effect. In these various settings, the effects of protection are closely tied to the interplay between nonlinear growth, dispersal, and the geometry of the protected region.

From a PDE perspective, our results are closely related to the study of the influence of domain geometry on equilibria of scalar semilinear equations. The classical results of Casten and Holland~\cite{CastenHolland1978} and Matano~\cite{Matano1979} establish, under their respective hypotheses, that stable nonconstant equilibria of scalar reaction--diffusion equations with homogeneous Neumann boundary conditions cannot exist in convex domains. More general geometric conditions for the nonexistence of nonconstant equilibria have been investigated by Nordmann~\cite{Nordmann2021}. Particularly relevant to our convex-domain result is Proposition~6.2 of Berestycki and Nirenberg~\cite{BerestyckiNirenberg1992}, which establishes that two distinct nonconstant equilibria of a scalar bistable equation with homogeneous Neumann boundary conditions in a convex domain cannot be ordered. In our analysis, it is instead the ordering of a solution of the scalar Neumann problem and a subsolution constructed from a positive Dirichlet solution in the exclusion zone that allows us to establish the spatial constancy of the former.

Our nonexistence result for the dumbbell geometry is related to the study of singular perturbations of domains in reaction--diffusion problems. In particular, Arrieta, Carvalho, and Lozada-Cruz~\cite{ArrietaCarvalhoLozada2006} investigated the behavior of equilibria of scalar reaction--diffusion equations in dumbbell domains as the width of the connecting channel tends to zero. Domain geometry also plays an important role in the propagation of solutions to scalar bistable equations. The influence of narrow passages and openings on the propagation and blocking of bistable fronts has been investigated by Berestycki, Bouhours, and Chapuisat~\cite{BerestyckiBouhoursChapuisat2016} and Berestycki, Hamel, and Matano~\cite{BerestyckiHamelMatano2026}; see also Bressan, Chiri, and Salehi~\cite{BressanChiriSalehi2022} for problems concerning the optimal control of propagation fronts. While these works concern scalar equations, the geometric mechanisms governing the spatial distribution and propagation of solutions are also of relevance to the question of coexistence in our system.

It is interesting to contrast our result for convex domains with the aforementioned results for scalar equations. While convexity precludes the existence of stable nonconstant equilibria of scalar semilinear equations with homogeneous Neumann boundary conditions, in our predator--prey system convexity facilitates the existence of nonconstant equilibria. Indeed, it is precisely the restrictions that convexity imposes on the structure of equilibria of the scalar prey equation that enable us to establish the existence of coexistence equilibria in the coupled system.

\subsection{Organization of this paper}
\label{sec:organization}

The remainder of this paper consists of four sections. In Section \ref{sec:general_coexistence}, we prove Theorem \ref{thm:general_coexistence}. Then we apply this theorem in Section \ref{sec:convex_coexistence} in the proof of Theorem \ref{thm:convex_coexistence}. Next, we describe the dumbbell counterexample and prove Theorem \ref{thm:dumbbell} in Section \ref{sec:dumbbell}. Finally, Section \ref{sec:discussion} summarizes the common themes of these results and their proofs.

\section{General coexistence}
\label{sec:general_coexistence}

In this section, we prove Theorem~\ref{thm:general_coexistence} which not only supports Theorem \ref{thm:convex_coexistence}, the main result of this paper, but also stands as a helpful result which may establish the existence of coexistence solutions in other geometric settings as well. The proof is based on a topological degree argument adapted from \cite{OP}. First, we review a global Harnack-type result proved as Lemma 2.8 in the authors' previous work \cite{OP}, which may be stated as follows: 
\begin{lemma}\label{lem:Harnack}
Given a bounded, connected, $C^2$ domain $D\subset\mathbb R^N$ and $M>0$, there exists $C=C(D,M)>0$ such that every nonnegative weak solution to
\begin{equation}
	\begin{cases}
		-\Delta z=c(x)z & x\in D\\
		\partial_\nu z=0 & x\in\partial D
	\end{cases}
\end{equation}
with $\Vert c\Vert_{L^\infty(D)}\leq M$ satisfies
\begin{equation}
	\max_{\overline D} z\leq C\min_{\overline D} z.
\end{equation}
\end{lemma}
Although Lemma 2.8 in \cite{OP} is stated for $c(x)=(\alpha u(x)-\gamma)/d_v$, its proof applies without change to arbitrary bounded coefficients $c$. We will also use this result in Section \ref{sec:dumbbell}.

Next, recall that for $w\in C(\overline\Omega)$, we denote by $\lambda[w]$ the principal eigenvalue of the Neumann operator $-d_v\Delta+\gamma-\alpha w$ in $A$. This eigenvalue has the variational characterization
\begin{equation}\label{eq:variational_formulation}
\lambda[w]=\inf_{\varphi\in H^1(A),\varphi\neq 0}\frac{\int_A(d_v|\nabla\varphi|^2+(\gamma-\alpha w)\varphi^2)\,dx}{\int_A\varphi^2\,dx}.
\end{equation}
The following classical lemma establishes basic properties of $\lambda[w]$:
\begin{lemma}\label{lem:eigenvalue_properties}
For $w_1,w_2\in C(\overline\Omega)$,
\[
|\lambda[w_1]-\lambda[w_2]|\leq\alpha\Vert w_1-w_2\Vert_\infty,\qquad
w_1\leq w_2\ \Longrightarrow\ \lambda[w_1]\geq\lambda[w_2].
\]
For every constant $c\in\mathbb R$, $\lambda[c]=\gamma-\alpha c$. In particular, $\lambda[1]=\gamma-\alpha<0$.
\end{lemma}
\begin{proof}
The first two assertions follow from \eqref{eq:variational_formulation}. For a constant $c$, the nonnegative gradient term and the test function $\varphi\equiv1$ give $\lambda[c]=\gamma-\alpha c$.
\end{proof}
\noindent As a consequence of Lemma \ref{lem:eigenvalue_properties}, if $U\equiv1$ is the only prey-only equilibrium satisfying $\zeta\leq U\leq1$, then the invasion hypothesis of Theorem~\ref{thm:general_coexistence} holds. This sufficient condition will be used in Section~\ref{sec:convex_coexistence}, and indeed, a similar argument is also used in \cite{OP}.

With these two preliminary results in place, we may proceed with the proof of Theorem \ref{thm:general_coexistence}.
\begin{proof}[Proof of Theorem \ref{thm:general_coexistence}]
We adapt the Leray--Schauder degree argument developed in \cite{OP}.

\medskip

\noindent\textbf{Step 1: Fixed-point formulation.} For $w\in C(\overline \Omega)$, let $\phi[w]$ be the positive eigenfunction defined on $\overline A$ associated with $\lambda[w]$, normalized by $\max_{\overline A}\phi=1$. Since $-d_v\Delta+(\gamma-\alpha w)$ is a self-adjoint elliptic operator and $A$ is connected, the principal eigenvalue $\lambda[w]$ is simple.  Lemma \ref{lem:eigenvalue_properties} gives Lipschitz continuity of $w\mapsto\lambda[w]$. A standard compactness argument using elliptic estimates for solutions to $-d_v\Delta\phi+(\gamma-\alpha w)\phi=\lambda[w]\phi$ gives continuity of the map $w\mapsto\phi[w]$ from $C(\overline\Omega)$ to $C(\overline A)$. For $0\leq w\leq1$, Lemma \ref{lem:eigenvalue_properties} gives $\gamma-\alpha\leq\lambda[w]\leq\gamma$, so the coefficient $(\lambda[w]-\gamma+\alpha w)/d_v$ is uniformly bounded. By Lemma \ref{lem:Harnack}, there exists $m>0$ so that
\begin{equation}\label{eq:phi_lower_bound}
	0<m<\phi[w]\leq 1
\end{equation}
for all $w\in C(\overline\Omega)$ such that $0\leq w\leq 1$. 

A pair $(u,v)$ is a coexistence equilibrium precisely when there is a scalar $s>0$ such that
\begin{equation}\label{eq:vector-scalar_system}
	\begin{cases}
		-d_u\Delta u=f(u)-\beta \mathbf 1_A su\phi[u] & x\in\Omega\\
		\partial_\nu u=0 & x\in\partial\Omega
	\end{cases},\qquad\text{and}\qquad \lambda[u]=0.
\end{equation}
In this case, $v=s\phi[u]$ and $s=\Vert v\Vert_{L^\infty(A)}$. We establish an upper bound $S$ such that any $u,s$ satisfying \eqref{eq:vector-scalar_system} must have $s\in(0,S)$.  Indeed, suppose $0\leq u\leq1$ and $s>0$ satisfy the elliptic equation in \eqref{eq:vector-scalar_system}, without necessarily satisfying $\lambda[u]=0$. Integrating that equation and applying \eqref{eq:phi_lower_bound}, we have
\begin{equation}
	\beta s m \int_A u\,dx\leq\beta s\int_A u\phi[u]\,dx=\int_\Omega f(u)\,dx\leq|\Omega|\,\Vert f\Vert_{L^\infty(0,1)}.
\end{equation}
Testing the eigenvalue equation with $\phi[u]$, we obtain
\begin{equation}
	\lambda[u]\geq\gamma-\alpha\frac{\int_A u\phi[u]^2\,dx}{\int_A\phi[u]^2\,dx}\geq\gamma-\frac{\alpha}{m^2|A|}\int_A u\,dx\geq\gamma-\frac{\alpha}{\beta s m^3}\frac{|\Omega|}{|A|}\Vert f\Vert_{L^\infty(0,1)}.
\end{equation}
Thus, there exists $S$ sufficiently large that if $s\geq S$, then $\lambda[u]>0$.

Define
\begin{equation}
	D=\{u\in C(\overline\Omega):\zeta<u<1\}\qquad\text{and}\qquad \mathcal D=D\times (0,S).
\end{equation}
We will formulate the problem of coexistence as a fixed-point problem on $\mathcal D$. Choose $K>\operatorname{Lip}_{[0,1]}(f)+\beta S$ so that the map $r\mapsto f(r)+(K-\beta S)r$ is strictly increasing on $[0,1]$. For $(u,s)\in\overline{\mathcal D}$, define $\mathcal F(u,s)=w$ as the solution to the linear equation
\begin{equation}\label{eq:prey_fixed_point_problem}
	\begin{cases}
		-d_u\Delta w+Kw=f(u)-\beta\mathbf 1_A s u\phi[u]+Ku & x\in\Omega\\
		\partial_\nu w=0 & x\in\partial\Omega.
	\end{cases}
\end{equation}
Due to standard $W^{2,p}$ estimates, $\mathcal F$ is continuous and compact. Thus, a solution $(u,s)\in\mathcal D$ to \eqref{eq:vector-scalar_system} satisfies the fixed-point relation:
\begin{equation}
	(u,s)=\mathcal G(u,s)=(\mathcal F(u,s),s-\lambda[u]).
\end{equation}

Let $\sigma(s)=1-s/S$ for $0\leq s\leq S$ (identified with a constant function on $\Omega$), and consider the homotopy
\begin{equation}
	H_\tau(u,s)=\left(u-\mathcal F(u,s),\lambda[(1-\tau)u+\tau\sigma(s)]\right).
\end{equation}
Note that $H_0$ is exactly $I-\mathcal G$ so zeros of $H_0$ in $\mathcal D$ are precisely the solutions to \eqref{eq:vector-scalar_system} corresponding in turn to coexistence equilibria of \eqref{eq:full_model}.  Each $H_\tau$ is the identity minus a compact map on the closure of the bounded open set $\mathcal D$. We show that the homotopy is admissible in the sense of Leray--Schauder degree in that there are no roots of $H_\tau$ on $\partial\mathcal D$ for any $\tau\in[0,1]$. Then we show that $\deg(H_1,\mathcal D,0)=1$.

\medskip

\noindent\textbf{Step 2: Homotopy admissibility.} In this step, we establish two results:
\begin{enumerate}
	\item[(i)] For all $s\in (0,S)$, $\mathcal F(\overline D,s)\subset D$,
	\item[(ii)] For all $\tau\in [0,1]$, $H_\tau$ has no zeros on $\partial\mathcal D$.
\end{enumerate}

First, observe that for $(u,s)\in\overline{\mathcal D}$, we have
\begin{equation}\label{eq:residual_bounds}
	0\leq f(\zeta)+K\zeta\leq f(u)+Ku-\beta\mathbf 1_A s u\phi[u]\leq K
\end{equation}
owing to the choice of $K$ and since $\zeta=0$ in $A$. This indicates that $\zeta$ and $1$ are respectively sub- and supersolutions of \eqref{eq:prey_fixed_point_problem}. Therefore, by the weak comparison principle, $\zeta\leq w\leq 1$ whenever $w=\mathcal F(u,s)$. The lower bound can be made strict because $w-\zeta$ is a nonnegative weak Neumann supersolution of $-d_u\Delta+K$. Hence, by the strong maximum principle up to the Neumann boundary (the weak Harnack inequality for supersolutions applies after local reflection in boundary coordinates), either $w>\zeta$ on $\overline{\Omega}$ or $w\equiv\zeta$. 

To exclude the latter possibility, we observe that due to \eqref{eq:residual_bounds}, $w$ is itself a nonnegative weak supersolution of $-d_u\Delta+K$.  Since $w\geq\zeta\not\equiv0$, the same maximum principle gives $w>0$ on $\overline\Omega$. As $\zeta=0$ in $A$, we have $w\not\equiv\zeta$ and therefore $w>\zeta$ on $\overline\Omega$. Similarly, if $s>0$, then the upper bound in \eqref{eq:residual_bounds} is strict on $A$: if $u<1$, then $f(u)+Ku<K$, and if $u=1$, the predation term is strictly positive. Therefore, the strong maximum principle applied to $1-w$ gives $w<1$ on $\overline{\Omega}$. Thus, we have proved (i).

Next, suppose for some $(u,s)\in\partial{\mathcal D}$ and some $\tau\in[0,1]$, we have $H_\tau(u,s)=(0,0)$. If $s\in (0,S)$, then (i) excludes such a zero. If $s=S$, then we have already seen $\lambda[u]>0$. Recall the monotonicity in Lemma \ref{lem:eigenvalue_properties}. Therefore $\sigma(S)=0$ gives
\begin{equation}
	H_\tau(u,S)=\left(u-\mathcal F(u,S),\lambda[(1-\tau)u]\right),
\end{equation}
and $\lambda[(1-\tau)u]\geq\lambda[u]>0$. Thus, $s\neq S$. Finally, if $s=0$, then $u$ solves \eqref{eq:prey_only} with $\zeta\leq u\leq 1$, so $(1-\tau)u+\tau\sigma(0)=(1-\tau)u+\tau\geq (1-\tau)u+\tau u=u$. Therefore, by the assumption \eqref{eq:predator_invasibility}
\begin{equation}
	\lambda[(1-\tau)u+\tau\sigma(0)]\leq \lambda[u]<0.
\end{equation}
This is again a contradiction, and it exhausts the last case. Therefore we have proved (ii).

\medskip

\noindent\textbf{Step 3: computation of topological degree.} By invariance of topological degree,
\begin{equation}
	\text{deg}(H_0,\mathcal D,0)=\text{deg}(H_1,\mathcal D,0).
\end{equation}
The second component of $H_1$ is $h(s)=\lambda[\sigma(s)]$, which can be computed directly: $h(s)=\gamma-\alpha\sigma(s)$. This is a strictly increasing function of $s$ with $h(0)=\gamma-\alpha<0$ and $h(S)=\gamma>0$, so there exists a unique $s^\ast\in (0,S)$ so that $h(s^\ast)=0$. Therefore, any zero of $H_1$ must occur when $s=s^\ast$, and the upper-triangular form of the homotopy leads to
\begin{equation}
	\text{deg}(H_1,\mathcal D,0)=\deg(I-\mathcal F(\cdot,s^\ast),D,0)\times\deg(h,(0,S),0).
\end{equation}
Indeed, replacing $s$ in $\mathcal F(u,s)$ by $(1-t)s+ts^\ast$ gives an admissible deformation to a product map, since every zero has $s=s^\ast$. The scalar degree is $1$ (since $h(s)$ is increasing). The other factor is also $1$ since $\mathcal F(\cdot,s^\ast)$ maps $\overline D$ into the convex set $D$. Consequently, $H_0$ has a zero $(u,s)$ in $\mathcal D$. Setting $v=s\phi[u]$ completes the proof.
\end{proof}

Alternatively, one may use Schauder's fixed-point theorem on $\overline{\mathcal D}$ with the map
\[
(u,s)\mapsto(\mathcal F(u,s),P_{[0,S]}(s-\lambda[u])).
\]
Here $P_{[0,S]}$ is the projection onto $[0,S]$. The comparison bounds ensure that the map takes $\overline{\mathcal D}$ into itself, and the eigenvalue signs at $s=0,S$ exclude fixed points there; for $0<s<S$ the projection identity gives $\lambda[u]=0$, and strict comparison gives a coexistence equilibrium.

\section{Coexistence in convex domains}
\label{sec:convex_coexistence}

In this section, we prove Theorem~\ref{thm:convex_coexistence} by verifying the hypotheses of Theorem~\ref{thm:general_coexistence}. We first recall the following lemma.
\begin{lemma}\label{lem:zeta}
For each $\eta\in(0,1)$ there exists $R_0=R_0(\eta,d_u,f,N)$ such that for $R\geq R_0$ there is a solution $\zeta$ of
\[
\begin{cases}
	-d_u\Delta\zeta=f(\zeta) & \text{in } B_R(a),\quad 0<\zeta<1,\\
	\zeta=0 & \text{on }\partial B_R(a),
\end{cases}
\]
Moreover, $\zeta(a)=\max_{\overline{B_R(a)}}\zeta>c_0$, where $c_0>\theta$ is such that
$\int_0^{c_0}f(s)\,ds=0$.
In addition, $\zeta\geq1-\eta$ in $B_{R/2}(a)$.
\end{lemma}
\begin{proof}
This is a classical existence result (see, for instance, \cite{BL}).
To obtain the quantitative bound, take the maximal solution $\zeta_R$ in $[0,1]$ on $B_R(0)$, obtained by sub- and supersolution iteration. For large $R$ it dominates the classical positive solution with maximum exceeding $c_0$. Domain inclusion and zero extension give monotonicity in $R$ and, for $|x|<R$,
\[
\zeta_R(x)\geq\zeta_{R-|x|}(0).
\]
By local elliptic estimates the increasing limit is an entire solution. By radial monotonicity (\cite{GNN}), $\zeta_R(x)\leq\zeta_R(0)$; the displayed inequality gives the reverse inequality in the limit. Thus the limit is constant; its value exceeds $c_0$, so it equals $1$. In particular, for $|x|\leq R/2$, $\zeta_R(x)\geq\zeta_{R/2}(0)\to1$. The strict upper bound follows from the strong maximum principle and the zero boundary data. Translation gives the result for general $a$.
\end{proof} We extend $\zeta$ by $0$ outside the ball $B_R(a)$, and use it as the subsolution for the prey equation in Theorem \ref{thm:general_coexistence}. Indeed, for every nonnegative $\varphi\in H^1(\Omega)$, integration by parts and $\partial_\nu\zeta\leq0$ on the sphere give
\[
d_u\int_\Omega\nabla\zeta\cdot\nabla\varphi
=\int_{B_R(a)}f(\zeta)\varphi+d_u\int_{\partial B_R(a)}\partial_\nu\zeta\,\varphi
\leq\int_\Omega f(\zeta)\varphi.
\] By \cite{GNN}, $\zeta$ is spherically symmetric, and decreasing away from the center:
\begin{equation}
\zeta(x)=Z(\rho)\qquad\text{where }\rho=|x-a|;\qquad Z'(\rho)<0\qquad\text{for }0<\rho<R.
\end{equation}

The main novelty (where convexity enters the argument) is the proof that the second hypothesis of Theorem \ref{thm:general_coexistence} holds, using the sufficient condition following Lemma~\ref{lem:eigenvalue_properties}. We will prove the following proposition:
\begin{proposition}\label{prop:u}
Let $\Omega\subset\mathbb R^N$ be a bounded convex $C^2$ domain and $B_R(a)\subset\Omega$. Let $\zeta$ be a positive Dirichlet solution of $-d_u\Delta\zeta=f(\zeta)$ on this ball, extended by zero, with $c_0<\max_{\overline{B_R(a)}}\zeta<1$. Suppose $u$ satisfies
\begin{equation}
	\begin{cases}
		-d_u\Delta u=f(u) & \text{in }\Omega,\quad 0<u\leq1 \text{ in }\Omega,\\
		\partial_\nu u=0 & \text{on }\partial\Omega,
	\end{cases}
\end{equation}
with $u\ge\zeta$ in $\Omega$. Then $u\equiv 1$.
\end{proposition}

The key to proving Proposition \ref{prop:u} is the following lemma:
\begin{lemma}\label{lem:lower}\label{lem:sliding_current} 
Under the hypotheses of Proposition \ref{prop:u}, $u\geq \max_{\overline\Omega}\zeta.$
\end{lemma}

\begin{proof}[Proof of Proposition~\ref{prop:u} given Lemma~\ref{lem:sliding_current}]

By Lemma~\ref{lem:sliding_current}, $\theta<u\leq1$. Integrating the equation and using the Neumann condition gives $\int_\Omega f(u)\,dx=0$. Since $f$ is nonnegative on $(\theta,1]$ and vanishes there only at $1$, we conclude $u\equiv1$.
\end{proof}

\begin{proof}[Proof of Lemma~\ref{lem:sliding_current}]
To prove this, consider an arbitrary point $a'\in\Omega$, $a'\neq a$. The segment $\{ta'+(1-t)a:\ t\in[0,1]\}$ joins $a$ to $a'$
and is contained in $\Omega$ by convexity. Let
\[
a_t=ta'+(1-t)a,\qquad\text{so } a_0=a\text{ and }a_1=a',
\]
and write $\zeta_t(x)=Z(|x-a_t|)$ (extended by $0$), so $\zeta_0=\zeta$.
We use the sliding method of Berestycki and Nirenberg~\cite{BN}: we slide the ball, translating $\zeta$ along the segment
(Figure~\ref{fig:sliding}).

\begin{figure}[ht]
	\centering
	\begin{tikzpicture}[x=1.4cm,y=3cm]
		\draw (-0.2,0) -- (6.5,0);
		\draw[<->] (0,-0.12) -- (6.2,-0.12) node[midway,below] {$\Omega$};
		\draw[thick,blue!60!black] (0,0.5) -- (6.4,1.14) node[right] {$u$};
		\foreach \c in {4.6,3.6} {
			\draw[dashed,gray,domain={\c-1.366}:{\c+1.366},samples=40] plot (\x,{0.74625-0.4*(\x-\c)*(\x-\c)});
		}
		\draw[thick,red!75!black,domain=1.159:3.891,samples=60] plot (\x,{0.74625-0.4*(\x-2.525)*(\x-2.525)});
		\fill[red!75!black] (2.4,0.74) circle (1.4pt);
		\node[red!75!black,below] at (2.525,0.7) {$\zeta_{t^*}$};
		\node[gray,above] at (3.6,0.75) {$\zeta_{t'}$};
		\node[gray,above] at (4.6,0.75) {$\zeta_{t''}$};
		\draw[->] (4.4,0.18) -- (2.8,0.18) node[midway,below] {sliding};
		\node[left,red!75!black,align=right] at (1.6,0.95) {first touching\\point $x_0$};
		\draw[->,red!75!black] (1.6,0.92) -- (2.35,0.76);
	\end{tikzpicture}
	\caption{Schematic one-dimensional picture of a hypothetical first contact: the bump $\zeta_t$ is translated until it touches the graph of $u$ for the first time (at $t=t^*$).}
	\label{fig:sliding}
\end{figure}
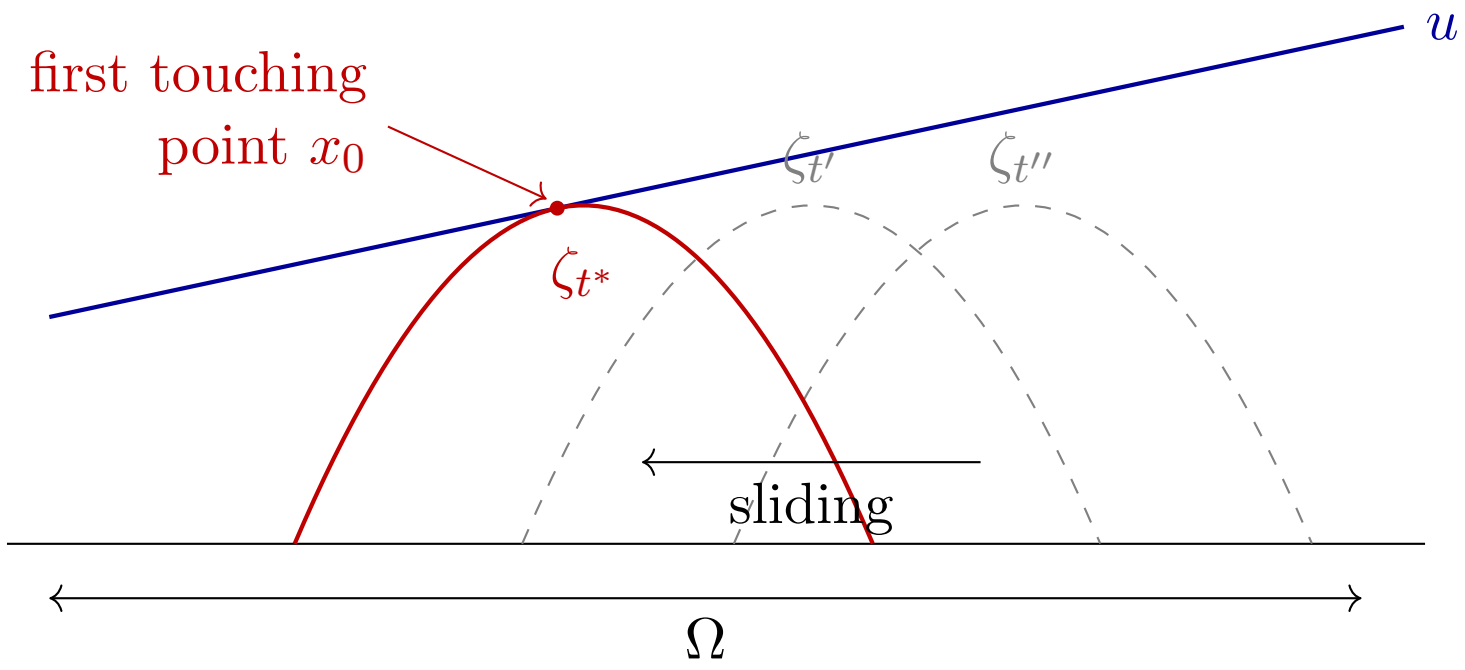

\smallskip
\noindent\textbf{Step 1: strict inequality at $t=0$.}
We know that $u\ge\zeta$ in $B_R(a)$. The difference $u-\zeta$ satisfies $-d_u\Delta(u-\zeta)=c(x)(u-\zeta)$ in $B_R(a)$, where
$c=\frac{f(u)-f(\zeta)}{u-\zeta}$ is bounded (set $c=0$ where $u=\zeta$). Since $u-\zeta\ge0$, writing the equation as
$-d_u\Delta(u-\zeta)+c^-(u-\zeta)=c^+(u-\zeta)\ge0$, the strong maximum principle~\cite[Thm.~3.5]{GT} shows that
either $u\equiv\zeta$ in $B_R(a)$ or $u>\zeta$ there. The first alternative is excluded, since $u>0=\zeta$ on $\partial B_R(a)\subset\overline\Omega$
($u>0$ on $\overline\Omega$ by the Hopf lemma and the Neumann condition). Outside $B_R(a)$ we have $u>0=\zeta$ as well. Therefore
$u>\zeta$ on the compact set $\overline\Omega$ and, by continuity and compactness, it follows that
\[
\min_{\overline\Omega}\,(u-\zeta)>0 .
\]

\smallskip
\noindent\textbf{Step 2: the sliding claim.}
We claim that for all $t\in[0,1]$,
\begin{equation}\label{eq:slide}
	u(x)\ \ge\ Z(|x-a_t|)\qquad\text{in } B_R(a_t)\cap\Omega
\end{equation}
(equivalently, $u\ge\zeta_t$ on $\overline\Omega$, since $\zeta_t=0<u$ outside the ball).

Let $m(t)=\min_{\overline\Omega}(u-\zeta_t)$, which is continuous by uniform continuity of the translated bumps. If the claim fails, let $t^*$ be the largest parameter such that $m(s)\geq0$ for every $s\in[0,t^*]$. Step~1 gives $t^*>0$, and continuity gives $t^*<1$ and $m(t^*)=0$. Let $w(x)=Z(|x-a_{t^*}|)$.

\smallskip
\noindent\textbf{Step 3: location of the contact point.}
There exists $x_0\in\overline{B_R(a_{t^*})}\cap\overline\Omega$ such that $u(x_0)=w(x_0)$.

\begin{itemize}
	\item \emph{$x_0\notin\partial B_R(a_{t^*})$.} Indeed $u(x_0)>0$ while $w=0$ on $\partial B_R(a_{t^*})$.
	\item \emph{$x_0\notin B_R(a_{t^*})\cap\Omega$.} Now $w$ is a solution  of $-d_u\Delta w=f(w)$ in $B_R(a_{t^*})$. As in Step~1,
	$u-w\ge0$ satisfies a linear equation with a bounded zero-order coefficient in the connected open set $B_R(a_{t^*})\cap\Omega$
	(an intersection of two convex sets). The difference quotient is defined to be zero at equality, as in Step~1. If $u(x_0)=w(x_0)$ at an interior point, the strong maximum principle gives $u\equiv w$ in $B_R(a_{t^*})\cap\Omega$,
	hence, by continuity, $u=w=0$ at the points of $\partial B_R(a_{t^*})\cap\overline\Omega$, which contradicts $u>0$. (This set is nonempty: otherwise, by connectedness and since $a_{t^*}\in\Omega$,
	$\Omega\subset B_R(a_{t^*})$; together with $B_R(a)\subset\Omega$ this would force $a_{t^*}=a$, i.e.\ $t^*=0$.)
	Thus $x_0\in B_R(a_{t^*})\cap\Omega$ is impossible by the maximum principle.
\end{itemize}
Hence it must be the case that
\[
x_0\in\partial\Omega\cap B_R(a_{t^*}).
\]

\smallskip
\noindent\textbf{Step 4: use of convexity.}
Since $\Omega$ is convex and $a_{t^*}\in\Omega$, the segment $(a_{t^*},x_0)$ is contained in $\Omega$
(Figure~\ref{fig:touch}). Let $\nu$ be the outward unit normal at $x_0$ and
\[
\rho=|a_{t^*}-x_0|\in(0,R),\qquad n=\frac{x_0-a_{t^*}}{|x_0-a_{t^*}|}.
\]
Then $\nu\cdot n>0$. Indeed, the open convex set $\Omega$ lies strictly on one side of its supporting hyperplane at $x_0$, namely
$\Omega\subset\{y:\ \nu\cdot(y-x_0)<0\}$, so $\nu\cdot(a_{t^*}-x_0)<0$.
Since $w$ is radial about $a_{t^*}$, its normal derivative at $x_0$ is the radial derivative times $\nu\cdot n$:
\[
\frac{\partial w}{\partial\nu}(x_0)=Z'(\rho)\,\nu\cdot n<0,
\]
because $Z'(\rho)<0$ and $\nu\cdot n>0$.

\begin{figure}[ht]
	\centering
	\begin{tikzpicture}[scale=2.2]
		\draw[thick,blue!60!black] (0,0) circle (1.5);
		\node[blue!60!black] at (-0.75,-1.25) {$B_R(a_{t^*})$};
		\draw[thick,domain=-1.5:2.4,samples=60] plot (\x,{1.1-0.435*(\x-0.7)-0.12*(\x-0.7)^2});
		\node at (2.0,-0.1) {$\partial\Omega$};
		\node at (-1.1,0.65) {$\Omega$};
		\fill (0,0) circle (0.8pt) node[below right] {$a_{t^*}$};
		\draw[<->] (-1.5,-0.12) -- (0,-0.12) node[midway,below] {$R$};
		\fill (0.7,1.1) circle (0.9pt) node[below right,xshift=2pt] {$x_0$};
		\draw[thick] (0,0) -- (0.7,1.1) node[pos=0.45,left] {$\rho$};
		\draw[->,thick,red!75!black] (0.7,1.1) -- ++(0.36,0.83) node[above] {$\nu$};
		\draw[->,thick,green!50!black] (0.7,1.1) -- ++(0.50,0.79) node[above right] {$n$};
	\end{tikzpicture}
	\caption{The contact point $x_0\in\partial\Omega\cap B_R(a_{t^*})$, with outward normal $\nu$ and radial direction $n$. }
	\label{fig:touch}
\end{figure}
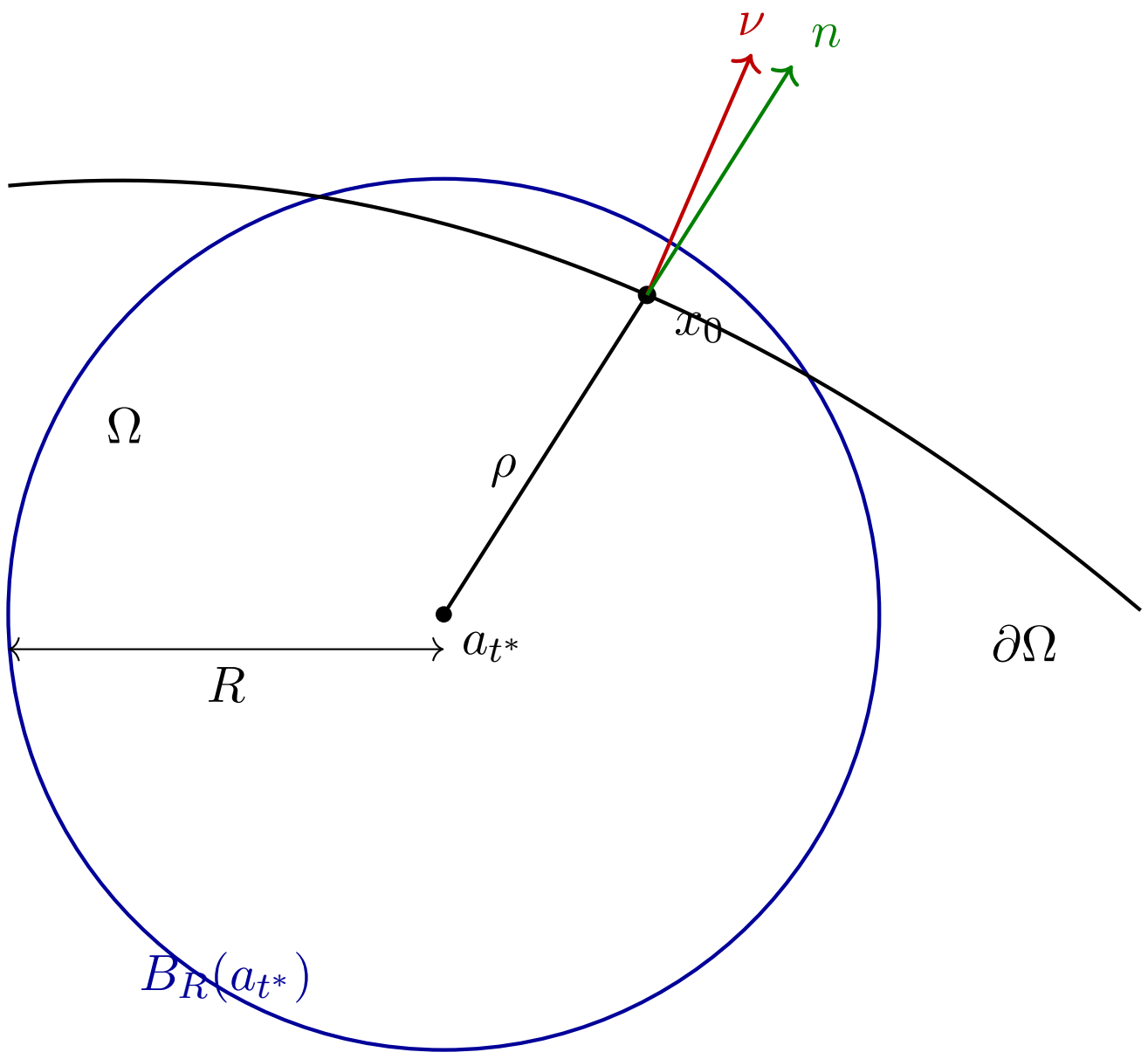

\smallskip
\noindent\textbf{Step 5: contradiction.}
Since $\partial_\nu u(x_0)=0$, we get
\[
\frac{\partial}{\partial\nu}(u-w)\Big|_{x_0}=-\frac{\partial w}{\partial\nu}(x_0)>0 .
\]

But $u-w\geq0$ with $(u-w)(x_0)=0$, so differentiability at the boundary minimum gives $\partial_\nu(u-w)(x_0)\leq0$. This is a contradiction. Hence $t^*=1$.

\smallskip
\noindent\emph{Conclusion.}
\eqref{eq:slide} holds for $t=1$, in particular at $x=a'$:
\[
u(a')\ \ge\ Z(0)=\zeta(a)\ >\ c_0 .
\]
Since $a'\in\Omega\setminus\{a\}$ was arbitrary and $u(a)\geq\zeta(a)$, continuity gives $u\geq\max_{\overline\Omega}\zeta>c_0$ on $\overline\Omega$. This proves Lemma~\ref{lem:sliding_current}, and therefore Proposition~\ref{prop:u}.
\end{proof}

\begin{proof}[Proof of Theorem~\ref{thm:convex_coexistence}]
The two uses of convexity in the sliding argument are the connectedness of $B_R(a_t)\cap\Omega$ and the sign of the normal derivative at a potential boundary contact. To conclude the proof of Theorem~\ref{thm:convex_coexistence}, the zero extension of $\zeta$ satisfies the first hypothesis of Theorem~\ref{thm:general_coexistence}. Proposition~\ref{prop:u} gives $U\equiv1$ as the only prey-only equilibrium in $[\zeta,1]$, and $\lambda[1]=\gamma-\alpha<0$. Thus Theorem~\ref{thm:general_coexistence} gives $u>\zeta$, and the quantitative bound follows from Lemma~\ref{lem:zeta}.
\end{proof}

\section{An exclusion zone alone is insufficient: the dumbbell case}
\label{sec:dumbbell}

We prove Theorem~\ref{thm:dumbbell} for the dumbbell domain \eqref{eq:dumbbell_geometry}, illustrated in Figure~\ref{fig:dumbbell_main}. Throughout this section, \eqref{eq:equilibria} is considered with $\Omega=\Omega_\varepsilon$ and $A=D_1$. The theorem shows that coexistence equilibria may be absent even when $R$ is large enough for $D_2$ to serve as a self-sustaining prey refuge. Condition \eqref{eq:eigenvalue_condition} implies $\gamma/\alpha<\theta$ (take $s=\theta$): the predator break-even prey density is below the Allee threshold. The condition compares the per-capita growth rates weighted by relative diffusivities. For a bistable nonlinearity with $f'(0)<0$, one can first choose $d_u\alpha/d_v$ sufficiently large and then $\gamma/\alpha$ sufficiently small to ensure the condition. The numerical parameters in Appendix~\ref{app:numerical_details} give an explicit example.

\subsection{Proof of Theorem \ref{thm:dumbbell}}

Here, we provide two helpful lemmas before proving Theorem \ref{thm:dumbbell}. Our first result is stated in generality, but we will use it to show that as the aperture where $A$ meets the channel $C_\varepsilon$ shrinks, the solution to the prey equation converges to a limit satisfying the homogeneous Neumann boundary conditions on all of $\partial A$.

\begin{lemma}\label{lem:vanishing_aperture_limit}
Let $A\subset\mathbb R^2$ be a fixed, bounded $C^2$ domain and let $p\in\partial A$. For each $n\in\mathbb N$, let $\Omega_n$ be a bounded Lipschitz domain containing $A$ so that for some sequence of positive numbers $r_n$ converging to zero,
\begin{equation}\label{eq:vanishing_boundary_overlap}
	\partial A\cap\Omega_n\subset B_{r_n}(p).
\end{equation}
Suppose that for each $n$, $u_n$ is a weak solution to $-\Delta u_n=h_n$ with homogeneous Neumann boundary conditions in $\Omega_n$ such that
\begin{equation}
	\sup_{n}\Vert u_n\Vert_{H^1(A)}<\infty,\qquad u_n|_A\to U\text{ in }L^2(A),\qquad h_n|_A\to h\text{ in }L^2(A).
\end{equation}
Then the limit $U\in H^1(A)$ and is a weak solution to $-\Delta U=h$ with homogeneous Neumann boundary conditions in $A$.
\end{lemma}
\begin{proof}
The argument relies on the zero $H^1$-capacity of a point in two dimensions. Since $u_n$ is bounded in $H^1(A)$ and converges in $L^2(A)$, we may, after passing to a subsequence, establish weak convergence $u_n|_A\rightharpoonup U$ in $H^1(A)$. Let $\mathcal S\subset C^\infty(\overline A)$ be the set of smooth test functions which vanish in a neighborhood of $p$. Choose $\varphi\in\mathcal S$. For $n$ sufficiently large that $\varphi|_{A\cap B_{r_n}(p)}\equiv 0$, define $\tilde\varphi_n$ equal to $\varphi$ on $A$ and $0$ on $\Omega_n\setminus A$. Then $\tilde\varphi_n\in H^1(\Omega_n)$, and $u_n$ satisfies
\begin{equation}
	\int_A \nabla u_n\cdot\nabla\varphi\,dx=\int_{\Omega_n}\nabla u_n\cdot\nabla\tilde\varphi_n\,dx=\int_{\Omega_n}h_n\tilde\varphi_n\,dx=\int_A h_n\varphi\,dx.
\end{equation}
Passing to the limit shows
\begin{equation}\label{eq:weak_solution_U}
	\int_A \nabla U\cdot\nabla\varphi\,dx=\int_A h\varphi\,dx.
\end{equation}

It remains to show that \eqref{eq:weak_solution_U} can be extended from $\varphi\in\mathcal S$ to $\varphi\in H^1(A)$. This amounts to showing that $\mathcal S$ is dense in $H^1(A)$. To see this, let $\chi\in C^\infty(\mathbb R)$ be such that $\chi(x)=0$ for $x\leq 0$ and $\chi(x)=1$ for $x\geq 1$. For $\varphi\in C^\infty(\overline A)$ and $n\geq 2$, define
\begin{equation}
	\xi_n(x):=\chi\left(2+\frac{\log|x-p|}{\log n}\right),\qquad \varphi_n(x):=\xi_n(x)\varphi(x),
\end{equation}
where we set $\xi_n(p)=0$. Then $\varphi_n\in\mathcal S$. Moreover,
\begin{equation}
	\int_A|\nabla\xi_n|^2\,dx\leq \frac{2\pi\Vert\chi'\Vert_{L^\infty}^2}{(\log n)^2}\int_{n^{-2}}^{n^{-1}}\frac{dr}{r}=\frac{2\pi \Vert\chi'\Vert_{L^\infty}^2}{\log n}\to 0.
\end{equation}
Since $\xi_n\to 1$ almost everywhere in $A$, it follows that $\Vert\varphi_n-\varphi\Vert_{H^1(A)}\to 0$. Indeed, $\nabla(\xi_n\varphi-\varphi)=(\xi_n-1)\nabla\varphi+\varphi\nabla\xi_n$, and both terms tend to zero in $L^2(A)$ by dominated convergence and the gradient estimate, respectively. By the density of $C^\infty(\overline A)$ in $H^1(A)$, the result holds.
\end{proof}

We now establish uniform bounds as $\varepsilon\to0$ on positive solutions to \eqref{eq:equilibria}.
\begin{lemma}\label{lem:uniform_bound}
Let $\Omega_\varepsilon,A$ be the dumbbell domain and fixed predator disk described above. Suppose that for some $0<\varepsilon\leq R$, $u_\varepsilon$ and $v_\varepsilon$ are weak, positive solutions to \eqref{eq:equilibria}. There exists a constant $C$ which depends on the model parameters and the fixed dumbbell dimensions $R$ and $L$, but not the channel width $\varepsilon$ such that for each $0<\varepsilon\leq R$,
\begin{equation}
	0<u_\varepsilon\leq 1,\qquad \Vert v_\varepsilon\Vert_{L^\infty(A)}\leq C,\qquad \Vert u_\varepsilon\Vert_{H^1(\Omega_\varepsilon)}\leq C.
\end{equation}
Moreover the normalized functions $\phi_\varepsilon:=v_\varepsilon/\Vert v_\varepsilon\Vert_{L^\infty(A)}$ are bounded in $W^{2,p}(A)$ for any fixed $1<p<\infty$.
\end{lemma}
\begin{proof}
Testing the prey equation with $(u_\varepsilon-1)_+$ gives $u_\varepsilon\leq 1$ because $f(u)<0$ for $u>1$ and predation $\beta \mathbf 1_A uv\geq 0$ since $u_\varepsilon,v_\varepsilon>0$. The domain areas $|\Omega_\varepsilon|$ are uniformly bounded for $0<\varepsilon\leq R$. Testing the predator and prey equations with $1$ yields
\begin{equation}
	\gamma\int_Av_\varepsilon\,dx=\alpha \int_A u_\varepsilon v_\varepsilon\,dx=\frac{\alpha}{\beta}\int_{\Omega_\varepsilon}f(u_\varepsilon)\,dx.
\end{equation}
Therefore,
\begin{equation}
	\int_A v_\varepsilon\,dx=\frac{\alpha}{\beta\gamma}\int_{\Omega_\varepsilon}f(u_\varepsilon)\,dx\leq\frac{\alpha}{\beta\gamma}\Vert f\Vert_{C^0([0,1])}|\Omega_R|
\end{equation}
Lemma \ref{lem:Harnack} gives $C_H>0$ depending only on model parameters and $A$ so that
\begin{equation}
	\sup_A v_\varepsilon\leq C_H\inf_A v_\varepsilon\leq\frac{C_H}{|A|}\int_A v_\varepsilon\,dx.
\end{equation}
Thus, $v_\varepsilon$ is bounded in $L^\infty(A)$.

Testing the prey equation with $u_\varepsilon$ gives
\begin{equation}
	d_u\int_{\Omega_\varepsilon}|\nabla u_\varepsilon|^2\,dx=\int_{\Omega_\varepsilon} u_\varepsilon f(u_\varepsilon)\,dx-\beta\int_A u_\varepsilon^2 v_\varepsilon\leq \Vert f\Vert_{C^0([0,1])}|\Omega_R|.
\end{equation}
Combining this with $0<u_\varepsilon\leq 1$ gives an $H^1(\Omega_\varepsilon)$ bound.

Finally, the $W^{2,p}$ boundedness of the normalized predator densities $\phi_\varepsilon$ follows directly from the $L^\infty$-boundedness of $u_\varepsilon$ and $\phi_\varepsilon$ together with standard $W^{2,p}$ elliptic estimates due to the linearity of the predator equation.
\end{proof}

Finally, we can prove Theorem \ref{thm:dumbbell}:
\begin{proof}[Proof of Theorem \ref{thm:dumbbell}]
We proceed by contradiction. There exists a sequence $0<\varepsilon_n\leq R$ decreasing monotonically to zero such that for each $n$, \eqref{eq:equilibria} has a positive solution pair $u_n,v_n$. By Lemma \ref{lem:uniform_bound} and compactness of $H^1(A)\hookrightarrow L^2(A)$, after passing to a subsequence, there exists $U\in H^1(A)$ such that
\begin{equation}\label{eq:prey_limits}
	u_n|_{A}\rightharpoonup U\text{ in }H^1(A),\qquad u_n|_A\to U\text{ in }L^2(A),\qquad 0\leq U\leq 1.
\end{equation}
Since the predator population may vanish in the limit, we normalize the predator densities. Set $\phi_n=v_n/\Vert v_n\Vert_{L^\infty(A)}$. Using the $W^{2,p}$ bounds provided by Lemma \ref{lem:uniform_bound} and compact embedding (taking $p>2$), we may also pass to a further subsequence such that
\begin{equation}
	\phi_n\to\phi\text{ in }C^1(\overline A),\qquad \phi\geq 0,\qquad \Vert\phi\Vert_{L^\infty(A)}=1.
\end{equation}
We may therefore conclude using \eqref{eq:prey_limits} that $\phi$ is a weak solution to
\begin{equation}\label{eq:limit_phi}
	\begin{cases}
		-d_v\Delta\phi=(\alpha U-\gamma)\phi & x\in A\\
		\partial_\nu \phi=0 & x\in\partial A.
	\end{cases}
\end{equation}
Since $\Vert\phi\Vert_{L^\infty}=1$, we may use Lemma \ref{lem:Harnack} to conclude that $\phi$ is strictly positive on $\overline A$. Let $k_n=\Vert v_n\Vert_{L^\infty(A)}$. Note that $k_n$ is bounded due to Lemma \ref{lem:uniform_bound}, so we may pass to a further subsequence such that $k_n\to k\geq 0$. Then, since $\phi_n$ converges uniformly to $\phi$, $v_n$ converges uniformly to some $V=k\phi\geq 0$ on $\overline A$. Note that $V$ may be identically zero.

The shrinking-ball hypothesis of Lemma~\ref{lem:vanishing_aperture_limit} is readily verified at $p=(-L/2+R,0)$. To identify the limiting prey equation, we may apply Lemma \ref{lem:vanishing_aperture_limit} with 
\begin{equation}
	h_n=\frac{1}{d_u}(f(u_n)-\beta \mathbf 1_A u_n v_n).
\end{equation}
The hypotheses of Lemma \ref{lem:vanishing_aperture_limit} are satisfied since $u_n|_A\to U$ and $h_n\to (f(U)-\beta UV)/d_u$ in $L^2(A)$. Therefore, $U$ is a weak solution to
\begin{equation}
	\begin{cases}
		-d_u\Delta U=f(U)-\beta UV & x\in A\\
		\partial_\nu U=0 & x\in\partial A.
	\end{cases}
\end{equation}

The limit $U$ is not identically zero. If it were, integrating \eqref{eq:limit_phi} would yield $\int_A\phi\,dx=0$, contradicting $\phi>0$. Let $g(r)=f(r)/r$ for $r>0$ and $g(0)=0$. Then $U$ satisfies 
\begin{equation}\label{eq:U_linear_version}
	-d_u\Delta U=(g(U)-\beta V) U
\end{equation}
in $A$.  Multiplying \eqref{eq:U_linear_version} by $\phi$ and integrating, we obtain
\begin{equation}
	d_u\int_A\nabla U\cdot\nabla\phi\,dx=\int_A(g(U)-\beta V)U\phi\,dx.
\end{equation}
Multiplying \eqref{eq:limit_phi} by $\frac{d_u}{d_v}U$ and integrating, we have simultaneously
\begin{equation}
	d_u\int_A\nabla U\cdot\nabla\phi\,dx=\frac{d_u}{d_v}\int_A(\alpha U-\gamma)U\phi\,dx.
\end{equation}
Subtracting,
\begin{equation}\label{eq:dumbbell_final_contradiction}
	\int_A\left[g(U)-\frac{d_u}{d_v}(\alpha U-\gamma)\right]U\phi\,dx=\beta \int_A UV\phi\,dx.
\end{equation}
On the one hand, the right-hand side of \eqref{eq:dumbbell_final_contradiction} is nonnegative (possibly zero since $V$ may be zero), but the left-hand side is negative  because $U\geq0$, $U\not\equiv0$, $\phi>0$, and the bracket is bounded above by a strictly negative constant wherever $U>0$. Therefore, we have arrived at a contradiction. Hence no sequence $u_n,v_n$ of coexistence equilibria can occur as the channel widths $\varepsilon_n$ tend to zero. Equivalently, there exists $\varepsilon_0>0$ so that for all $0<\varepsilon<\varepsilon_0$, \eqref{eq:equilibria} has no solutions with $u>0$ and $v>0$.

\end{proof}

The argument is not specific to the dumbbell shape: it applies to any family of bounded Lipschitz prey domains containing a fixed connected $C^2$ predator domain $A$, with uniformly bounded areas and satisfying \eqref{eq:vanishing_boundary_overlap}. In particular, the dumbbell junctions can be smoothed outward in shrinking neighborhoods without changing the argument or the fixed predator disk. The capacity argument also extends to dimensions $N>2$, where ordinary radial cutoffs suffice.

The limiting argument excludes not only coexistence in the isolated predator domain but also a predator-free limiting equilibrium with zero principal predator invasion eigenvalue.

\subsection{Numerical investigation of equilibria in the dumbbell geometry}
\label{sec:numerical_results}

The nonexistence theorem \ref{thm:dumbbell} shows that a sufficiently narrow connection between a predator-occupied region and an exclusion zone can prevent stationary coexistence, even when that exclusion zone is capable of sustaining a prey population in the face of arbitrarily large predator populations. Theorem \ref{thm:dumbbell} does not, however, identify the width at which a coexistence branch terminates or describe the mechanism by which it vanishes as the channel narrows.

In this section, we numerically investigate these questions for a two-dimensional dumbbell domain. We compute two branches of stationary solutions as the channel width varies, examine their spectral stability in the full predator--prey system, and investigate the predator-free equilibrium branch to which the coexistence branch is connected. The two branches we investigate are:
\begin{itemize}
\item[i.] The computed branch of coexistence solutions which vanishes when the channel becomes sufficiently narrow,
\item[ii.] The branch of nonconstant prey-only equilibria that branch (i) meets at the point where the predator population vanishes.
\end{itemize}

To compute the values of equilibria along these branches, we use a finite element method PDE solver \cite{BrennerScott2008} combined with pseudo-arclength continuation \cite{CliffeSpenceTavener2000}. Details on the numerical methods used, parameter values at which we evaluate the solutions, and the steps taken to validate them are found in Appendix \ref{app:numerical_details}. For the numerical calculations, we use the dumbbell geometry \eqref{eq:dumbbell_geometry} with $R=2$ and $L=10$. 

To investigate the disappearance of positive coexistence equilibria, we compute a positive coexistence equilibrium for a relatively wide channel and continue it as $\varepsilon$ decreases. The computed spectra indicate that the equilibrium is stable for sufficiently wide channels. As the channel narrows, a complex-conjugate pair of eigenvalues crosses the imaginary axis at $\varepsilon_{\mathrm{Hopf}}$, and the equilibrium loses stability. Numerical continuation of nearby periodic solutions and stability calculations indicate a supercritical Hopf bifurcation, with a branch of periodic solutions on the narrower-channel side that is stable near the bifurcation. The computed first Lyapunov coefficient is negative, and Floquet calculations support orbital stability at three sampled periodic solutions; see Appendix~\ref{app:numerical_details} for the numerical checks and their limitations.

The branch of coexistence equilibria persists beyond its loss of stability at $\varepsilon_{\mathrm{Hopf}}$. As $\varepsilon$ decreases further, the total predator population declines and the branch approaches a predator-free equilibrium until at a second critical value $\varepsilon_{\mathrm{ext}}$, another eigenvalue reaches zero, and the total predator population is also effectively zero. While the predator population vanishes at $\varepsilon_{\mathrm{ext}}$, the prey population at this point is positive and nonconstant, with prey densities near $1$ in the right disk and the channel, but transitioning sharply to near $0$ where the channel reaches the left disk. This is a point on a branch of predator-free equilibria meeting the coexistence equilibria in a numerically identified transcritical bifurcation at channel width $\varepsilon_{\mathrm{ext}}$. At this point, the computed predator invasion eigenvalue has a simple zero, and a local reduction gives nonzero crossing and quadratic coefficients. Signed continuation follows the nonzero branch on both sides of the crossing.

At the transcritical bifurcation, neither branch is spectrally stable, but continuing the predator-free branch in increasing $\varepsilon$ reveals a saddle-node bifurcation occurring at a third critical value $\varepsilon_{\mathrm{fold}}$. Although the branches exchange stability in the critical predator direction, a positive prey eigenvalue makes both unstable in the full system near the crossing.
Continuing through the fold toward smaller widths reveals a second branch of nonconstant predator-free equilibria, with computed spectra indicating stability at the equilibria examined.

\begin{figure}[!htb]
\centering
\includegraphics[width=.9\textwidth]{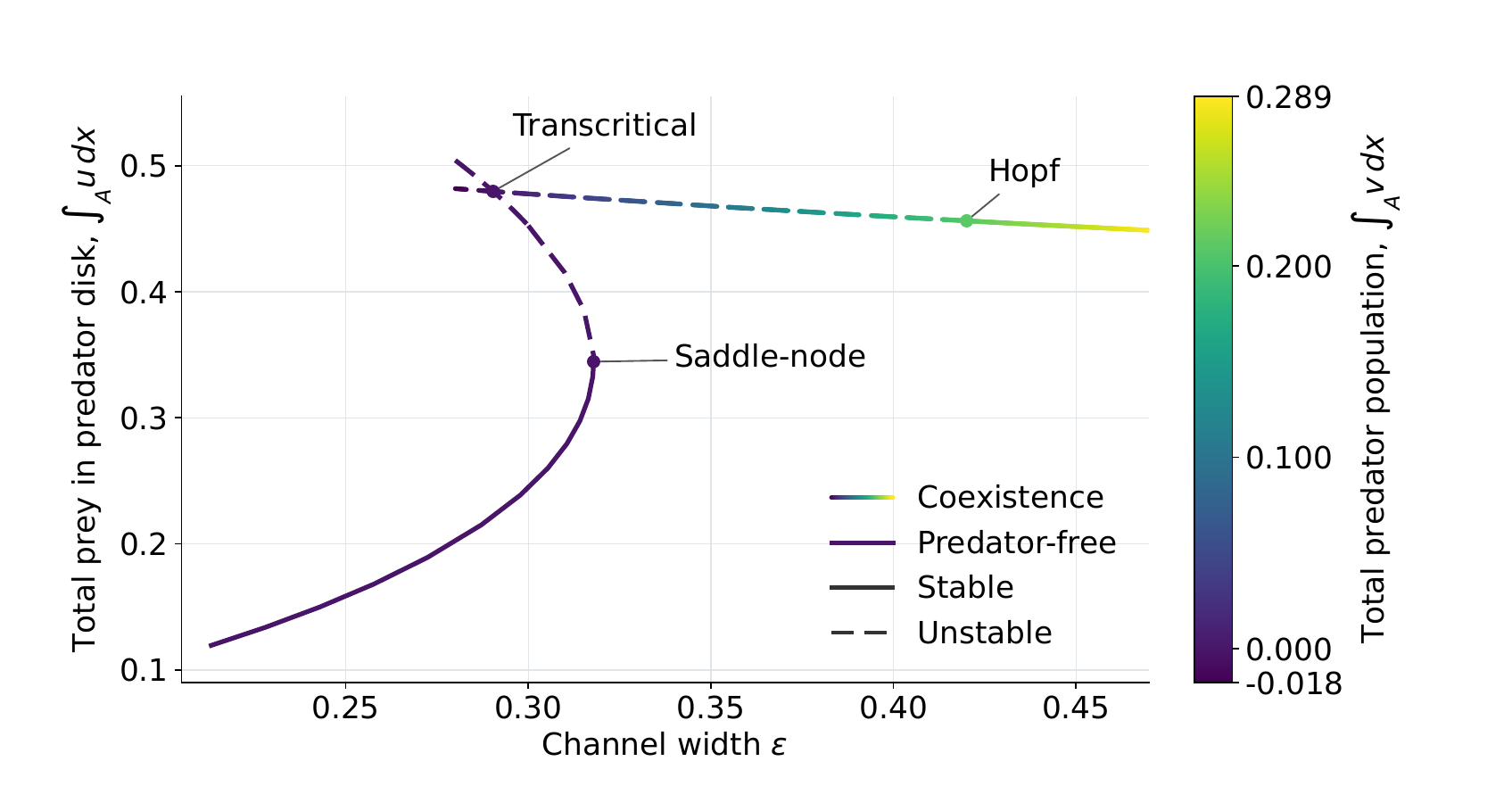}
\caption{The total prey population within the predator domain $A$ vs. channel width $\varepsilon$ along both branches, showing the locations of all three bifurcations. Solid and dashed curves indicate spectral stability and instability in the full system, respectively. These classifications are inferred from computed spectra and checks at selected equilibria; additional crossings between sampled points are not ruled out. Along the coexistence solution branch, the color indicates the total predator population. The continuation of this branch below the transcritical bifurcation is formal in the sense that predator density becomes negative past this point. The predator population reaches zero at the transcritical bifurcation.}
\label{fig:bifurcation}
\end{figure}

For the parameter values studied, we find $\varepsilon_{\mathrm{ext}}<\varepsilon_{\mathrm{fold}}<\varepsilon_{\mathrm{Hopf}}$ (approximately $0.2904$, $0.3179$, and $0.4200$, respectively). Between the transcritical and saddle-node widths, the computed branches contain a positive equilibrium and two distinct nonconstant predator-free equilibria. The disappearance of the computed positive equilibrium branch does not by itself establish dynamical predator extinction. The computations follow the branches shown and do not exclude additional branches at intermediate widths. Figure \ref{fig:bifurcation} shows both branches of equilibria studied and the bifurcations they undergo.

\section{Discussion}
\label{sec:discussion}

Our results show that the effect of an exclusion zone in the predator--prey problem depends strongly on the geometry of the problem. Specifically, the shape of the prey domain as well as the shape and size of the exclusion zone matter. In a convex prey domain, a sufficiently large ball protected from predation supports a coexistence equilibrium. The proof shows that a predator-free population that remains sufficiently abundant in this ball must fill the entire prey domain, making it vulnerable to invasion by predators. In the dumbbell geometry, by contrast, the numerical results show that a predator-free population can remain abundant in the exclusion zone while nearly absent from the predator habitat. Moreover, for the parameters in Theorem~\ref{thm:dumbbell}, a sufficiently narrow channel prevents coexistence equilibria altogether. Thus, an exclusion zone can sustain prey without necessarily sustaining a coexistence equilibrium.

A common thread in our existence and nonexistence results is the principal eigenvalue of the predator operator $-d_v\Delta+\gamma-\alpha u$. At a predator-free equilibrium, this eigenvalue describes predator invasibility---whether or not a small perturbation involving the introduction of predators leads to a growing predator population. In Theorem~\ref{thm:general_coexistence}, strict negativity of this eigenvalue at all prey-only equilibria above a protected subsolution leads to the admissibility of the homotopy used in the proof of Theorem \ref{thm:general_coexistence}. In Theorem~\ref{thm:convex_coexistence}, the uniqueness of the prey-only equilibrium $u\equiv 1$ among solutions exceeding $\zeta$ ensures that this eigenvalue is negative. In the dumbbell problem, \eqref{eq:limit_phi} shows that this eigenvalue vanishes at the limiting prey density in the proof of nonexistence, although the limiting predator density need not vanish. Moreover, the numerical results in Section~\ref{sec:numerical_results} indicate a branch of stable, non-invasible predator-free equilibria for widths between $\varepsilon_{\mathrm{ext}}$ and $\varepsilon_{\mathrm{fold}}$. At $\varepsilon=0.28$, the computed predator-free equilibrium lies above a protected subsolution.\footnote{A coexistence equilibrium is also found numerically for widths between $\varepsilon_{\mathrm{ext}}$ and $\varepsilon_{\mathrm{fold}}$; the presence of a non-invasible predator-free equilibrium alone does not rule out coexistence.}

One interpretation of the dumbbell result is that the narrowness of the channel connecting the exclusion zone to the predator habitat limits the replenishment of prey in the predator habitat. Moreover, the bistable nature of the growth function $f$ means that it is possible for prey to diffuse too quickly for reproduction to sustain the prey densities necessary for predator growth. This effect is independent of the size of the exclusion zone---if \eqref{eq:eigenvalue_condition} is met, even a large reservoir of prey cannot sustain a predator population at equilibrium by replenishing the prey in the predator habitat through a sufficiently narrow channel.

In our previous work \cite{OP}, we established the existence of coexistence equilibria when the predator habitat is surrounded by a sufficiently thick annular exclusion zone, without requiring convexity of the prey domain. Taken together, the results of these two papers suggest two distinct geometric mechanisms that facilitate coexistence: strong connectivity between the predator habitat and the exclusion zone, and convexity of the prey domain without any additional connectivity requirement. A natural direction for future work is to develop a more general geometric condition for coexistence that interpolates between these two settings, accounting for the interplay between the size and shape of the exclusion zone, its connectivity to the predator habitat, and the overall geometry of the prey domain.

\section*{Declarations}

\subsection*{Acknowledgments}
The authors are very thankful to William Fagan for many enlightening discussions on the theme of predator--prey systems in mismatched domains.

\subsection*{Funding}
This research received no external funding.

\subsection*{Declaration of competing interests}
The authors declare that they have no competing interests.

\subsection*{Data and code availability}
The numerical code used to generate the results of Section \ref{sec:numerical_results} will be made publicly available alongside a forthcoming paper devoted to the numerical investigation of the predator--prey model studied here.

\subsection*{AI use declaration}
The authors used artificial intelligence tools (ChatGPT and Claude) to create tikz code for Figures \ref{fig:examples}--\ref{fig:touch} and for writing the python code used to produce the results in Section \ref{sec:numerical_results}, including Figure \ref{fig:bifurcation}. Additionally, the AI tools consulted on proof strategy and presentation of some of the results and for proofreading the final manuscript. In some cases, AI-suggested text was accepted. However, the results, their proofs, and most discussions in this paper were written by the authors. The authors reviewed and approve of all text of this paper and accept responsibility for it.

\appendix

\section{Numerical details}
\label{app:numerical_details}

\subsection{Numerical methods}

We use the geometry defined in \eqref{eq:dumbbell_geometry}, with $R=2$, $L=10$, and variable channel width $\varepsilon$.

We use the bistable nonlinearity $f(u)=u(1-u)(u-\theta)$ with parameters \begin{equation}
d_u=0.05,\quad d_v=0.1,\quad \alpha=1,\quad \beta=0.5,\quad \gamma=0.1,\quad \theta=0.2.
\end{equation}
Note that these parameters satisfy the condition \eqref{eq:eigenvalue_condition} of Theorem \ref{thm:dumbbell}:
\begin{equation}
\sup_{0<s<1}\left(\frac{f(s)}{s}-\frac{d_u}{d_v}(\alpha s-\gamma)\right)=\sup_{0<s<1}-s^2+0.7s-0.15=-0.0275<0.
\end{equation}

We discretize the stationary equations using piecewise-linear finite elements on triangular meshes that conform to polygonal approximations of the boundary of $\Omega_\varepsilon$ and the interface of the predator domain $A$. Prey density is represented on the full mesh, while predator density is represented on the submesh corresponding to $A$. The meshes are generated with Gmsh \cite{GeuzaineRemacle2009} using smaller target element sizes in and around the channel and larger target sizes in the disks. The stationary finite-element equations are assembled using a separate implementation based on NumPy and SciPy \cite{HarrisEtAl2020,VirtanenEtAl2020}. Time-dependent transient simulations use a DOLFINx-based finite-element solver \cite{BarattaEtAl2025} on similarly constructed meshes.

Stationary solutions are computed using Newton iteration and followed as $\varepsilon$ varies using pseudo-arclength continuation. This permits continuation through turning points at which $\varepsilon$ ceases to be a locally monotone parameter along the solution branch. During continuation, the mesh is deformed to accommodate changes in the channel width and regenerated when its quality deteriorates. 

To assess spectral stability, we linearize the semidiscrete evolution equations at each equilibrium and compute selected eigenvalues of the generalized eigenvalue problem,
\begin{equation}
Jz=\lambda Mz,
\end{equation}
where $J$ is the Jacobian of the finite-element reaction--diffusion residual and $M$ is the mass matrix. We compute selected eigenvalues of the sparse generalized eigenvalue problem using SciPy's ARPACK-based solver, employing shift-invert calculations near the imaginary axis and direct targeting of eigenvalues with largest real part at selected  equilibria. Eigenvalues with positive real part indicate spectral instability of the computed equilibrium.

At the Hopf point, the first Lyapunov coefficient is approximately $-11.2531$ on the finer mesh and $-10.9591$ on the standard mesh, using the same eigenvector normalization. We computed nearby periodic solutions by Fourier collocation, continuing in first-harmonic amplitude on a fixed-connectivity spatial mesh. Floquet multipliers were obtained by integrating the variational equation over one period. At three sampled orbits, the leading nontrivial multipliers range from $0.439$ to $0.877$, supporting orbital stability there. The computed phase multipliers are within $5\times10^{-5}$ of one. The resolved periodic branch reaches $\varepsilon\approx0.4001$; its further continuation and eventual termination remain undetermined.

At the transcritical crossing, the computed predator invasion eigenvalue has a simple zero. A discrete local reduction gives nonzero crossing and quadratic coefficients, and signed continuation follows the nonzero branch on both sides. The predator-free equilibrium also has a positive prey eigenvalue, approximately $0.0481$ on the finer mesh, and is therefore unstable in the full system at the crossing.

\subsection{Numerical reliability}

The numerical methods used here are based on standard finite-element discretization and pseudo-arclength continuation techniques. Rather than undertaking a comprehensive validation study, which would be outside the scope of this paper (and which is included in forthcoming work), we assess numerical reliability through spatial refinement, nonlinear residuals, and consistency checks during mesh deformation and remeshing.

In particular, we repeat the continuation calculations along both branches at two spatial resolutions. Table \ref{tab:continuation-meshes} shows the number of triangular elements, and the sizes of elements for each mesh and along each branch. Note that since the mesh is recomputed along each branch as its quality degrades, the number of mesh elements increases as $\varepsilon$ becomes small. The maximum recorded residual along either branch's finer mesh (in the $\Vert\cdot\Vert_\infty$ norm) is approximately  $5.35\times 10^{-9}$. We also monitor the changes in solution fields and total populations introduced by remeshing. Across remeshing events, the maximum relative corrections in the solution fields and integrated populations were approximately $0.18\%$ and $0.49\%$, respectively.

\begin{table}[ht]
\centering
\begin{tabular}{llcccc}
	\hline
	Branch & Mesh & Width interval & Disk target & Channel target
	& Triangles \\
	\hline
	Coexistence
	& Standard & $\varepsilon\in[0.28,\,2.9]$ & $0.30$ & $\varepsilon/5$
	& $1{,}196$--$2{,}638$ \\
	& Finer    & $\varepsilon\in[0.28,\,2.9]$ & $0.20$ & $\varepsilon/8$
	& $2{,}572$--$5{,}474$ \\
	Predator-free
	& Standard & $\varepsilon\in[0.21317,\,0.31783]$ & $0.20$ & $\varepsilon/8$
	& $5{,}474$--$7{,}392$ \\
	& Finer    & $\varepsilon\in[0.21317,\,0.31783]$ & $0.15$ & $\varepsilon/10$
	& $5{,}474$--$13{,}466$ \\
	\hline
\end{tabular}
\caption{Mesh resolution used in the equilibrium continuations. Triangle counts are taken over the width interval shared by the standard and finer runs for each branch. The disk and channel targets are respectively the characteristic lengths of the mesh edges within the dumbbell disks and in the channel, with a smooth transition between these sizes in the region near where the channel meets each disk.}
\label{tab:continuation-meshes}
\end{table}

Table \ref{tab:bifurcation-mesh-comparison} shows the estimated locations of the bifurcations identified and discussed in Section \ref{sec:numerical_results} at the two resolutions. The close agreement between the two resolutions supports the reported ordering and approximate locations of these bifurcations. The values quoted in Section~\ref{sec:numerical_results} are rounded finer-mesh estimates; the two-mesh differences are not error bounds.

\begin{table}[ht]
\centering
\begin{tabular}{lccc}
	\hline
	Bifurcation & Standard mesh & Finer mesh & Relative difference \\
	\hline
	Hopf (coexistence branch)
	& $0.4201942$ & $0.4200406$ & $0.0366\%$ \\
	Transcritical (between both branches)
	& $0.2908812$ & $0.2903612$ & $0.1791\%$ \\
	Saddle-node (predator-free branch)
	& $0.3180528$ & $0.3178817$ & $0.0538\%$ \\
	\hline
\end{tabular}
\caption{Estimated bifurcation widths on the standard and finer
	meshes.}
\label{tab:bifurcation-mesh-comparison}
\end{table}

\bibliographystyle{plain}
\bibliography{references}

\end{document}